\documentclass[11pt]{amsart}

\usepackage[colorlinks=true,citecolor=cyan,backref=page]{hyperref}

\usepackage[square,sort&compress,comma,numbers]{natbib}
\usepackage{nicefrac,xcolor,upref}

\usepackage{amscd,amsthm,amsmath,amssymb,amsfonts}

\usepackage{mathrsfs}

\newtheorem{theorem}{Theorem}[section]
\newtheorem{lemma}[theorem]{Lemma} 
 
\newtheorem{definition}[theorem]{Definition} 
\newtheorem{problem}[theorem]{Problem} 
\newtheorem{corollary}[theorem]{Corollary}

\newtheoremstyle{named}{}{}{\itshape}{}{\bfseries}{.}{.5em}{\thmnote{#3's }#1}
\theoremstyle{named}
\newtheorem*{namedineq}{Inequality}

\numberwithin{equation}{section}

\def\Q{{\mathbb {Q}}}
 
\def\Z{{\mathbb Z}}  
\def\R{{\mathbb R}}

\def\A{{\mathbb A}} 
 
\def\eps{{\varepsilon}}

\def\cD{{\mathcal D}}

\def\beq{\begin{equation}}
\def\eeq{\end{equation}}

\def\beq{\begin{equation}}
\def\eeq{\end{equation}}

\def\sep{{\rm sep}}

\begin {document}

%\hfill{\it Draft}

\vskip 8mm

\title{On the distance between two algebraic numbers}

\author{Yann Bugeaud}
\address{I.R.M.A., UMR 7501, Universit\'e de Strasbourg
et CNRS, 7 rue Ren\'e Descartes, 67084 Strasbourg Cedex, France}
%\address{Institut universitaire de France}
\email{bugeaud@math.unistra.fr}


\maketitle

\begin{abstract}
The classical Liouville Inequality bounds from below the distance between two distinct algebraic numbers in 
terms of their heights and degrees. We prove that it is best possible, up to a 
multiplicative constant. 
\end{abstract}

\section{Introduction and results}     \label{sec1}

The (na\"\i ve) height $H(P)$ of  an integer
polynomial $P(X)$ is
the maximum of the absolute values of its
coefficients.
The height $H(\xi)$ of a complex algebraic number $\xi$ is the height of 
its minimal defining polynomial over $\Z$. 

In 1844, Liouville \cite{Liou} established an explicit lower bound for the distance from a 
given real, irrational, algebraic number to an arbitrary rational number. 
His result has then been extended by Brauer \cite{Bra29}, Bombieri \cite{Bom58}, and G\"uting \cite{Gu61,Gu67}, 
among others, who have bound from below the distance between two distinct algebraic numbers. 
%Liouville's Inequality is nowadays a common term to denote (...)
The following version of Liouville's Inequality is 
a direct consequence of \cite[Corollary A.2]{BuLiv}; see
also \cite[Section 3.5]{WaLiv} for a collection of Liouville type inequalities involving 
several variables and the Weil height. 

%\begin{namedthm}[Liouville's inequality]
%\begin{namedineq}[Liouville's inequality]
\begin{namedineq}[Liouville]
%\begin{lemma}[Liouville's inequality]
Let $n,m$ be integers with $n \ge m \ge 1$. 
Let $\xi$ and $\zeta$ be distinct non-zero algebraic
numbers of degree $n$ and $m$, respectively.
Then we have
\beq
|\xi - \zeta | \ge \kappa(n,m) \, H(\xi)^{-m} \, H(\zeta)^{-n},  \label{Liouvineq}
%2 \, (n+1)^{-m/2} \, (m+1)^{-n/2}
%\, \max\{ 2^{-n} \, (n+1)^{-(m-1)/2},
%2^{-m} \,  (m+1)^{-(n-1)/2} \}.
\eeq
where $\kappa(n,m) = 2^{-n} \, (n+1)^{-(2m+n)/2}$. 
%\end{lemma}
\end{namedineq}
%\end{namedthm}

In the sequel, we focus on the values of the exponents of $H(\xi)$ and $H(\zeta)$ 
and not % interested in %trying to improve 
on the value  of $\kappa(n,m)$.
We say that Liouville's Inequality is best possible for the pair of degrees $(n,m)$ if
in \eqref{Liouvineq} the exponents $-m$ and $-n$ cannot be replaced by exponents $-u$ and $-v$, respectively, with
$u \le m$ and $v \le n$, one at least of the inequalities being strict. 
Since, for every positive integer $a$, we have $a^{-1} - (a+1)^{-1} = (a(a+1))^{-1}$, Liouville's Inequality
is best possible for the pair of degrees $(1,1)$.
Quite surprisingly, the question of the optimality of Liouville's Inequality does not seem to have been 
much studied until now. 

Let $n$ be a positive integer. In 2004,
Bugeaud and Mignotte \cite{BuMi04} proved that Liouville's Inequality is best possible 
for the pairs of degrees $(n,1)$ and $(n,n)$. 
Very recently, Badziahin \cite{Bad26} proved the same result for the pair $(3,1)$ (his explicit 
construction has a special interest, discussed in Section \ref{sec3}); see also Dubickas 
\cite[Theorem 3]{Dub26}. 
The main purpose of this note is to show in a fully explicit way the 
optimality of Liouville's Inequality for an arbitrary pair of degrees. 
This is achieved by a slight modification of the examples given in \cite{BuMi04}.

\begin{theorem}   \label{main} 
Let $m, n, a$ be integers with $n \ge m \ge 2$ and $a \ge 3$. Set 
$$
P_{m,a}(X) = X^m - a X + 1, \quad Q_{n,m,a}(X) = a X^n - X^{n-1} + X^m- a X + 1.
$$
Let $\alpha_{m,a}$ and $\beta_{n,m,a}$ be the roots of $P_{m,a} (X)$ and $Q_{n,m,a}(X) $, respectively, which are 
the closest to $a^{-1}$. Then, we have
%there exists a positive real number $\kappa_{m,n}$, depending only on $m$ and $n$, such that 
\beq     \label{diff}
| \alpha_{m,a} - a^{-1}| < 2 a^{-m-1}   \quad \hbox{and}  \quad | \alpha_{m,a} - \beta_{n,m,a} |  <  2 a^{-n-m},
\eeq
if $a$ is sufficiently large in terms of $n$. 
Consequently, Liouville's Inequality is optimal for 
every pair of positive integers.
%the pairs $(m, 1)$ and $(n, m)$. 
%Since $| \alpha_{m,a} - a^{-1}| < 2 a^{-m-1}$, Liouville's theorem is optimal for the pair $(m, 1)$. 
\end{theorem}

Let $m, n$ be integers with $n \ge m \ge 2$. 
It follows from \eqref{diff} combined with Liouville's Inequality that the polynomials 
$P_{m,a}(X)$ and $Q_{n,m,a}(X)$ are irreducible over $\Q$ for every sufficiently large integer $a$. 
Furthermore, it follows from a slightly refined form of \eqref{diff} that the degree of the 
number field $\Q (\alpha_{m,a}, \beta_{n,m,a})$ is equal to the product $mn$, if $a$ 
is sufficiently large; see Section \ref{sec2} for a proof of both assertions. 

The examples of effectiveness for the Thue--Siegel theorem (which provides an improvement 
on Liouville's Inequality for rational approximation to real algebraic numbers of degree at least three) 
given by Bombieri \cite[Section V]{Bom82} 
are the roots $\gamma_{m, a}$ close to $a$ of the integer polynomials $X^m - a X^{m-1} + 1$. He observed that 
$|a^{-1} - \gamma_{m,a}^{-1}| < (a-1)^{-m-1}$ (this shows that Liouville's Inequality is best possible for the pair of degrees $(m,1)$) 
and used this to get an effective improvement of the exponent 
of irrationality of $\gamma_{m, a}$ given by Liouville's Inequality.

Let $p$ be a prime number, $\Q_p$ the field of $p$-adic numbers, and $| \cdot |_p$ the $p$-adic 
absolute value normalized by $|p|_p = p^{-1}$. 
The height of a $p$-adic algebraic number is the height of 
its minimal defining polynomial over $\Z$. 
A version of Liouville's Inequality holds in this setting.  
Let $n,m$ be integers with $n \ge m \ge 1$. 
Let $\xi$ and $\zeta$ be distinct non-zero $p$-adic algebraic
numbers of degree $n$ and $m$, respectively.
Then we have
\beq
|\xi - \zeta |_p \ge \kappa^*(n,m,p) \, H(\xi)^{-m} \, H(\zeta)^{-n},  \label{Liouvp}
%2 \, (n+1)^{-m/2} \, (m+1)^{-n/2}
%\, \max\{ 2^{-n} \, (n+1)^{-(m-1)/2},
%2^{-m} \,  (m+1)^{-(n-1)/2} \}.
\eeq
for some positive $\kappa^* (n,m,p)$. 

For an integer $a \ge 1$, the choice 
$$
\xi = \frac{p^a}{1 - p^a} = p^a + p^{2a} + p^{3a} + \ldots , \quad \zeta = \frac{p^a}{1 + p^a} = p^a - p^{2a} + p^{3a} - \ldots 
$$ 
shows that the 
$p$-adic Liouville Inequality is optimal for the pair of degrees $(1, 1)$. 

By using the same ideas as in the proof of Theorem \ref{main}, we establish its $p$-adic analog. 

\begin{theorem}   \label{mainpadic} 
Let $m, n, a$ be integers with $n \ge m \ge 2$ and $a \ge 1$. Set 
$$
P^*_{m,a}(X) = p^a X^m -  X + p^a, \quad Q^*_{n,m,a}(X) = X^n - p^a X^{n-1} + p^a X^m-  X + p^a. 
$$
Let $\alpha^*_{m,a}$ and $\beta^*_{n,m,a}$ be the $p$-adic roots of $P^*_{m,a} (X)$ and $Q^*_{n,m,a}(X) $, respectively, which are 
the closest to $p^a$ with respect to the $p$-adic norm. Then, we have
%there exists a positive real number $\kappa_{m,n}$, depending only on $m$ and $n$, such that 
\beq     \label{diffpadic}
|\alpha^*_{m,a} - p^a|_p \le p^{-a(m+1)}   \quad \hbox{and}  \quad |\alpha^*_{m,a} - \beta^*_{n,m,a} |_p \le p^{-a(n+m)}. 
\eeq
%if $a$ is sufficiently large in terms of $n$. 
Consequently, $p$-adic Liouville's Inequality is optimal for the pairs $(m, 1)$ and $(n, m)$. 
Thus, it is optimal for every pair of positive integers.
%the pairs $(m, 1)$ and $(n, m)$. 
%Since $| \alpha_{m,a} - a^{-1}| < 2 a^{-m-1}$, Liouville's theorem is optimal for the pair $(m, 1)$. 
\end{theorem}

For an integer $n \ge 1$, we let $\A_n$ denote the set of real algebraic numbers of degree $n$.  
Badziahin \cite{Bad26}  studied possible variants of Liouville's Inequality and introduced the 
sets $\cD_{n,m}$ defined below. 

\begin{definition} 
Let $n,m$ be integers with $n \ge m \ge 1$. 
Let $u, v$ be nonnegative real numbers. 
We say that the sets $\A_n$ and $\A_m$ are $(u,v)$-apart (equivalently, $(u,v)$ is an $(n,m)$-admissible pair) 
if there exists a positive, absolute 
constant $c_{n,m}$ such that 
$$
|\xi - \zeta| > c_{n,m} \, H(\xi)^{-u} H(\zeta)^{-v},
$$
for all distinct real algebraic numbers $\xi$ in $\A_n$ and $\zeta$ in $\A_m$. %  with $\xi \not= \zeta$. 
Set
$$
\cD_{n,m} := \{ (u, v) \in \R_{\ge 0}^2 : \hbox{the sets $\A_n$ and $\A_m$ are $(u,v)$-apart} \}. 
$$
\end{definition}

Liouville's Inequality asserts that $(n,m)$ is an $(m,n)$-admissible pair, for every pair $(n, m)$ of
positive integers. 
%Badziahin was the first to consider the determination of the sets $\cD_{n,m}$. 
The next statement summarizes the known results on the sets $\cD_{n,m}$. 

\begin{theorem}  \label{DBBD}
%Let $n$ be a positive integer. 
Let $n,m$ be integers with $n \ge m \ge 1$. 
Let $u, v$ be nonnegative real numbers. 
If $n> m$ and the pair $(u, v)$ is $(n,m)$-admissible, then $u \ge m$ and $v \ge m+1$. 
The pair $(u,v)$ is $(n+1,n)$-admissible if and only if $u \ge n$ 
and $v \ge n+1$. 
The pair $(u,v)$ is $(n,n)$-admissible if and only if $u \ge n$ 
and $v \ge n$.
Any point $(u,v)$ in $\cD_{3,1}$ with $2 \le v \le 3$ satisfies $u + 3v \ge 10$. 
For $n \ge 3$, any point $(u,v)$ in $\cD_{n,1}$ with $2 \le v \le n$ satisfies $u + 2 v \ge 2 n +1$. 
\end{theorem}

The first assertion of Theorem \ref{DBBD} is \cite[Proposition 1]{Dub26}. It implies the 
second one, which is \cite[Theorem 2]{Dub26}. The third assertion easily follows from \cite[Theorem 2.11]{BuLiv}, the 
fourth one is 
\cite[Theorem 4]{Bad26}, while the last one follows from the construction in \cite{BuDu14}; see 
Section \ref{sec3} for more details and the connection with root separation.   

Furthermore, Badziahin \cite[Theorem 2]{Bad26} proved that, under the $abc$-conjecture, every 
pair $(u, v)$ with $2 < v \le 3$ and $u + 3v > 10$ is in the set $\cD_{3,1}$.

Since $a = H(\alpha_{m,a}) \le H(\beta_{n,m,a}) \le a + 1$, 
for any sufficiently large integer $a$, 
Theorem \ref{main} implies at once the following new  result on the sets $\cD_{n,m}$. 

\begin{corollary}
Let $n,m$ be integers with $n \ge m \ge 1$. 
Let $u, v$ be nonnegative real numbers. 
If $(u,v)$ is an $(n,m)$-admissible pair, then $u+v \ge n+m$. 
\end{corollary}

We give the (short) proofs of Theorems \ref{main} and \ref{mainpadic} in Sections \ref{sec2} 
and \ref{sec2padic}, respectively,  
and discuss in Section~\ref{sec3} a connection between root separation of integer 
polynomials and examples of pairs of algebraic numbers achieving 
optimality in Liouville's Inequality.

\section{Proof of Theorem \ref{main}}    \label{sec2}

In the course of the proof, we need a classical result on heights of products of polynomials, usually referred to
as Gelfond's Lemma. The following version is a particular case of \cite[Lemma A.3]{BuLiv}.

\begin{lemma}  \label{GL}
Let $P_1(X)$ and $P_2(X)$ be nonconstant integer polynomials of degrees $n_1$ and $n_2$, respectively. 
Then, we have 
$$
2^{-n_1-n_2} H(P_1) H(P_2) \le H (P_1 P_2) \le 2^{n_1 + n_2} H(P_1) H(P_2).
$$
\end{lemma}

We keep the notation of Theorem \ref{main}. 
We have
$$
P_{m, a}( a^{-1}) = a^{-m} \quad \hbox{and} \quad 
P_{m, a}( a^{-1} + 2 a^{-m-1}) < 0,
$$
%if $a$ is sufficiently large (
since $a \ge 3$ and $m \ge 2$. Consequently, the polynomial $P_{m,a} (X)$ vanishes on the interval 
$(a^{-1}, a^{-1} + 2 a^{-m-1})$ and $| \alpha_{m,a} - a^{-1} | < 2 a^{-m-1}$. 

Consider the polynomial $f_m(X) := X^m - T (X - 1)$ with coefficients in $\Q[T]$. 
As $f_m (1 + T^{-1})$ is in $T^{-1} \Q[[T^{-1}]]$ and $f'_m (1 + T^{-1}) = - T + m + \ldots$ is not in 
$T^{-1} \Q[[T^{-1}]]$, the polynomial $f_m(X)$ has a root $\rho_m := 1 + T^{-1} + \ldots $ in $\Q[[T^{-1}]]$. 
This root can be expressed as 
$$
\rho_m = 1 + c_{1,m} T^{- 1} + c_{2,m} T^{-2} +  c_{3,m} T^{-3} + \ldots ,
$$
where the $c_{j,m}$'s are rational numbers, depending only on $j$ and $m$. By plugging 
this expression of $\rho_{m}$ into the polynomial equation $f_m(X) = 0$, we 
get that $c_{1,m} = 1$,  
$c_{2,m} = m$, $c_{3,m} = m(3m-1)/2$, etc. More precisely, for $j \ge 2$, the number $c_{j,m}$ can be expressed 
as a linear form in $c_{1,m}, \ldots , c_{j-1,m}$ with coefficients being multinomial coefficients, thus 
$c_{j,m}$ is a positive integer. 

Since $a \alpha_{m,a}$ is a root of $X^m - a^m (X-1)$, we deduce that $\alpha_{m,a}$ 
%of $P_{m, a}(X)$ which is the closest to $a^{-1}$ 
can be expressed as 
$$
\alpha_{m, a} = a^{-1} (1 + c_{1,m} a^{- m} + c_{2,m} a^{-2m} +  c_{3,m} a^{-3m} + \ldots ).
$$
%where the $c_{j,m}$'s are rational numbers, depending only on $j$ and $m$. By replacing 
%this expression of $\alpha_{m, a}$ in the polynomial equation $c_{1,m} = 1$,  
%$c_{2,m} = m$, $c_{3,m} = m(3m-1)/2$, etc. For $j \ge 2$, the number $c_{j,m}$ can be expressed 
%as a linear form in $c_{1,m}, \ldots , c_{j-1,m}$ with coefficients being multinomial coefficients. 
Thus, we obtain that 
$$
Q_{n,m,a}(\alpha_{m, a} ) = a^{-n-m+1} + O(a^{-n-2m+1})
$$
and 
$$
Q_{n,m,a}(\alpha_{m, a} + 2 a^{-n - m} ) < 0, 
$$
if $a$ is sufficiently large -- which we shall assume now. 
Consequently, the polynomial $Q_{n,m,a} (X)$ has a root $\beta_{n,m,a}$ satisfying 
\beq  \label{rootdiff}
| \alpha_{m, a} - \beta_{n,m,a}| < 2 a^{-n - m}. 
\eeq
It follows from Lemma \ref{GL} that 
$$
H(\alpha_{m, a}) \le 2^m a  \quad \hbox{and} \quad
H( \beta_{n,m,a}) \le 2^n (a+1) < 2^{n+1} a, 
$$
thus, we get from \eqref{rootdiff} that 
\beq \label{albe}
| \alpha_{m, a} - \beta_{n,m,a}| < 2^{2mn + m + 1} \, H( \alpha_{m, a})^{-n} \, H( \beta_{n,m,a})^{-m}. 
\eeq
This shows that \eqref{Liouvineq} is best possible and completes the proof of Theorem \ref{main}. 

If the degree of $\alpha_{m, a}$ were smaller than $m$ or the degree of $\beta_{n,m,a}$ were smaller than $n$, then 
\eqref{albe} would contradict \eqref{Liouvineq} when $a$ is sufficiently large, since 
$H(\alpha_{m, a}) \ge 2^{-m} a$ and $H( \beta_{n,m,a}) \ge  2^{-n} a$, by Lemma \ref{GL}. 
Consequently, the polynomials 
$P_{m,a}(X)$ and $Q_{n,m,a}(X)$ are irreducible over $\Q$ for every sufficiently large integer $a$ and, 
for $n > m$, we deduce from \eqref{rootdiff} that 
$$
| \alpha_{m, a} - \beta_{n,m,a}| < 2 H( \alpha_{m, a})^{-n} \, H( \beta_{n,m,a})^{-m},
$$
which is slightly better than \eqref{albe}. 
%if $a$ is sufficiently large. 
%If $n=m$, then $H( \beta_{n,m,a}) = a+1$, and we get 
%$$
%| \alpha_{n, a} - \beta_{n,n,a}| < 3 H( \alpha_{n, a})^{-n} \, H( \beta_{n,n,a})^{-n},  
%$$
%if $a$ is sufficiently large. 
%This shows that \eqref{Liouvineq} is best possible and completes the proof of Theorem \ref{main}. 

Let us conclude this section by mentioning that a refinement of \eqref{Liouvineq} asserts that, under the 
assumption of Liouville's Inequality stated above, there is a positive $\kappa' (n,m)$ such that 
$$
|\xi - \zeta | \ge \kappa'(n,m) \, H(\xi)^{- D / n} \, H(\zeta)^{- D / m}, 
$$
where $D$ is the degree of the field $\Q(\xi, \zeta)$. This is a particular case of \cite[Proposition 3.14]{WaLiv}; see
also \cite[p. 30]{WaLN74}. Combined with the above results, 
it implies that the degree of the number field $\Q (\alpha_{m,a}, \beta_{n,m,a})$ is equal to $mn$, when $a$
is sufficiently large.

\section{Proof of Theorem \ref{mainpadic}}    \label{sec2padic}

Let $m, n, a$ be integers with $n \ge m \ge 2$ and $a \ge 1$.  
With $c_{1,m}, c_{2, m}, \ldots$ defined in Section \ref{sec2}, 
the $p$-adic integers $\alpha^*_{m,a}$ can be written as
\begin{align*}
\alpha^*_{m,a} & = p^a (1 + c_{1,m} p^{a m} + c_{2,m} p^{2 a m} +  c_{3,m} p^{3 a m} + \ldots )  \\ 
%& = p^a (1 + p^{a m} + c_{2,m} p^{2 a m}  +  c_{3,m} p^{3 a m}  +   \ldots ). 
& = p^a  + p^{a (m + 1)} + c_{2,m} p^{a (2m + 1)}  +  c_{3,m} p^{a (3m+1)}  +   \ldots  
\end{align*}
Since $c_{j,m}$ is a positive integer for $j \ge 1$, the series converges $p$-adically, but it does 
not give the Hensel expansion of $\alpha^*_{m,a}$ because $c_{j,m}$ may exceed $p^{a (jm + 1)}$. 
In particular, we get 
$$
|\alpha^*_{m,a} - p^a|_p \le p^{-a(m+1)} . 
$$
%and
%\beq \label{exp}
%|\alpha^*_{m,a} - (p^a + p^{a(m+1)}) |_p \le p^{-a(2m + 1)}.  
%\eeq
Recall that we have set
$$
P^*_{m,a}(X) = p^a X^m -  X + p^a, \quad Q^*_{n,m,a}(X) = X^n - p^a X^{n-1} + P^*_{n,m,a}(X).
%p^a X^m-  X + p^a.
$$
Define
\beq  \label{defh}
h = \lceil \frac{n - 1}{m} \rceil
\eeq
and 
$$
\rho_{h, m, a} := p^a  + p^{a (m + 1)} + \ldots + c_{h,m} p^{a (hm + 1)}, \quad  \rho^*_{h, m, a} = \alpha^*_{m, a} - \rho_{h, m, a}. 
$$
Since $h \ge 1$, we have 
\beq \label{first}
| \rho_{h, m, a}^n - p^a \rho_{h, m, a}^{n-1} |_p \le p^{-a(m+n)}. 
\eeq
Since $P^*_{n,m,a}( \alpha^*_{m,a} ) = 0$ and 
%$| \alpha^*_{m,a}  - \rho_{h, m, a} |_p \le p^{-a (hm + m+ 1)}$, we get 
$$
P^*_{n,m,a}(  \rho_{h, m, a} ) = p^a ( \alpha^*_{m, a} - \rho^*_{h, m, a} )^m -  \alpha^*_{m, a}  + p^a + \rho^*_{h, m, a},
$$
we get 
$$ 
| P^*_{n,m,a}(  \rho_{h, m, a} )|_p  \le | \rho^*_{h, m, a} |_p \le p^{-a (hm + m + 1)}.
$$
Combined with \eqref{first} and the definition of $Q^*_{n,m,a}(X)$, we conclude from \eqref{defh} that 
$$
|Q^*_{n,m,a}(  \rho_{h, m, a}  ) |_p \le p^{-a(m+n)}.
$$
Since $|(Q^*_{n,m,a})' (  \rho_{h, m, a} )|_p = 1$, Hensel's Lemma as stated on page 48 of \cite{Rob00}
asserts that the polynomial $Q^*_{n,m,a}(X)$ has a root $\beta^*_{n,m,a}$ in $\Z_p$ 
satisfying $|\beta^*_{n,m,a} - \rho_{h, m, a}  |_p \le p^{-a(m+n)}$. 
We deduce from \eqref{defh} that
$$
|\alpha^*_{m,a} - \beta^*_{n,m,a} |_p \le p^{-a(n+m)}. 
$$
This completes the proof of Theorem \ref{mainpadic}.

\section{Connection with root separation of reducible polynomials}   \label{sec3}

For a separable
integer polynomial $P(X)$ of degree $d \ge 2$
and distinct roots $\alpha_1, \ldots , \alpha_d$, set
$$
\sep(P) = \min_{1 \le i < j \le d} \, |\alpha_i - \alpha_j|
$$
and define the quantity $e(P)$ by
$$
\sep(P) = H(P)^{-e(P)}.
$$
Following the notation introduced in \cite{BuMi10}, for an integer $d \ge 2$, set
$$
e(d) := \limsup_{{\rm deg}(P) = d, H(P) \to + \infty} e(P)
$$
and
$$
e_{{\rm irr}} (d) := \limsup_{{\rm deg}(P) = d, H(P) \to + \infty} e(P),
$$
where the latter limsup is taken over irreducible integer polynomials
$P(X)$ of degree $d$.
A classical result of Mahler \cite{Mah64}
asserts that $e(d) \le d-1$ for every $d \ge 2$
and it is easy to check that $e_{{\rm irr}}(2)=e(2)=1$.
Evertse \cite{Ev}
and Sch\"onhage  \cite{Sch} proved, independently, that
$e_{{\rm irr}}(3)=e(3)=2$. Rather surprisingly,
no other value of $e(d)$ is known. 
%The determination of the exact values of $e(d)$ and $e_{{\rm irr}} (d)$
%and $e_{{\rm irr}}^*(d)$ has been investigated by several authors over the
%past ten years, 
We direct the reader to \cite{BuMi10,BuDu14} for references.

In 2014, Bugeaud and Dujella \cite{BuDu14} established the following lower bound for~$e(d)$. 

\begin{theorem}[Bugeaud and Dujella, 2014] \label{tm1}
We have %$e(4) \ge 5/2$ and, 
$$
%e(4) \ge \frac{5}{2} \quad \hbox{and} \quad 
e(d)  \geq \frac{2d-1}{3}, \quad d \ge 4. 
$$
\end{theorem}

Before their result, all the previously known
lower bounds for $e(d)$ were of the form $d/2 + O(1)$.
Observe that, for positive integers $n,m$ with $n+m = d$, the (reducible) 
polynomials $P_{m,a} (X) Q_{n,m,a} (X)$ show that we have $e(d) \ge d/2$.

%To prove Theorem \ref{tm1} they constructed parametric families
%of integer polynomials. 
For an integer $d \ge 4$ and a positive integer $a$, 
the reducible polynomials constructed in the proof
of Theorem \ref{tm1} are products of the linear polynomial
$L_a (X) = (a^2 + 3a  +1) X - (a+2)$ with an irreducible
polynomial $R_{d-1, a} (X)$ of degree $d-1$ and height
of order $a$, which
%. They then showed that $R_{d-1, a} (X)$ 
has a root
$y_{d-1,a}$ very close to the root $x_a = (a+2)/(a^2 + 3 a + 1)$
of $L_a(X)$. Namely, we have
$$
|y_{d-1,a} - x_a| \ll \frac{1}{a^{2d-1}} \asymp \frac{1}{ H(y_{d-1,a})^{2d-1}}
\asymp \frac{1}{H(y_{d-1,a})^{2d-1-z} H(x_a)^{z/2} }, 
$$
for every $z$ with $4 \le z \le 2 (d-1)$, since $H(x_a) \asymp H(y_{d-1,a})^2$. 
This gives the last statement of Theorem \ref{DBBD} (with $n=d-1$ and $v = z/2$). 
Here and below, the numerical constants implicit in $\ll$ and $\asymp$ depend at most on 
$a$ and $d$. 
Observe that this example also shows that Liouville's Inequality is best possible for the pair of degrees $(d-1, 1)$.

Badziahin \cite{Bad26} constructed an infinite family of pairs $(\xi_a, p_a/q_a)$ of algebraic numbers, where 
$\xi_a$ is cubic, $p_a / q_a$ is rational, and 
$$
H(p_a/q_a) \asymp q_a \asymp H(\xi_a)^3, \quad \Bigl| \xi_a - \frac{p_a}{q_a} \Bigr| \ll \frac{1}{H(\xi_a)^{10}}  
\asymp \frac{1}{H(\xi_a)^{10  - z} q_a^{z/3}},
$$
for every $z$ with $6 \le z \le 9$. This gives the penultimate statement of Theorem \ref{DBBD}. 
By considering the quartic polynomials $(q_a X - p_a) S_a(X)$, where $S_a(X)$ is the minimal defining polynomial of $\xi_a$ 
over $\Z$, we obtain at once the following new lower bound for $e(4)$ (although this is not written in \cite{Bad26}, 
this result should be credited to Badziahin), which improves the inequality $e(4) \ge 7/3$ given in Theorem \ref{tm1}. 

\begin{theorem}[Badziahin, 2026] \label{tm2}
We have $e(4) \ge 5/2$. 
\end{theorem}

While the present paper was submitted, the paper \cite{Pej26} appeared on the webpage of its author. 
It contains the following improvement of Theorem \ref{tm1} when $d=5$. 

\begin{theorem}[Pejkovi\'c, 2026] \label{tm3}
We have $e(5) \ge 22/7$. 
\end{theorem}

All these results suggest the following problem. 

\begin{problem}   \label{pb}
Let $n, m$ be positive integers with $n \ge m+2$. 
Let $c > 1$ be a real number. 
For any $\eps > 0$, to find a positive $\kappa(n,m, \eps)$
and infinitely many pairs $(\xi, \zeta)$ of algebraic numbers, with 
$\deg(\xi) = n$, $\deg(\zeta) = m$, and 
$$
|\xi - \zeta| \le \kappa(n,m, \eps) \, H(\xi)^{-m} H(\zeta)^{-n}, \quad 
H(\xi)^{c - \eps} < H(\zeta) < H(\xi)^{c+ \eps}.
$$
\end{problem}

%The above Problem asks for ... 
%With its notation, a positive answer for a triple $(n,m,c)$ would imply that 
%... in $\cD(n,m)$. 
A positive answer to Problem \ref{pb} for a triple $(n, m, c)$ would imply
the existence of (reducible) integer polynomials of degree $m+n$, with arbitraily large height $H$ and two distinct roots at a 
distance at most equal to a constant independent of $H$ times $H^{-(m+nc - n \eps)/(c+1 + \eps)}$, giving then the lower bound 
$$
e(m+n) \ge \frac{m+nc}{c+1}.
$$
This observation has been, independently, made in \cite{Pej26}. 
We hope this will stimulate subsequent works. 

\section*{Acknowledgement}
The author is thankful to Art\=uras Dubickas
for valuable comments on an earlier version of this text. 
He is also grateful to the referees for the detailed reports
and for asking him to include the proof of Theorem \ref{mainpadic}.

\end{document}